\makeatletter
\disable@package@load{stix}{}
\disable@package@load{charis}{}
\makeatother
\documentclass[a4paper,fleqn]{cas-sc}
\usepackage{lmodern}
\usepackage[numbers,sort&compress]{natbib}
\usepackage{amsthm,mathtools}
\usepackage{enumitem}
\usepackage[expansion=false]{microtype}
\usepackage{url}
\newif\ifreleased
\releasedtrue
\newif\ifjournal
\journalfalse
\ifjournal\else
\ExplSyntaxOn
\cs_set:Npn \__first_footerline: { \group_begin: \small \sffamily \__short_authors: \group_end: }
\ExplSyntaxOff
\fi
\setlist{nosep}

\newtheorem{theorem}{Theorem}[section]
\newtheorem{lemma}[theorem]{Lemma}
\newtheorem{proposition}[theorem]{Proposition}
\newtheorem{corollary}[theorem]{Corollary}
\theoremstyle{remark}

\newcommand{\Q}{\mathbb Q}
\newcommand{\N}{\mathbb N}
\newcommand{\pos}[1]{(#1)_+}

\newcommand{\paperTitle}{How large must a common first increment be to make two knapsack hulls realizable?}
\hypersetup{pdftitle={\paperTitle},pdfauthor={Prashant Chaudhary; Kapil Khandelwal},
  pdfkeywords={knapsack, Lagrangian dual, value function, inverse optimization, weak submajorization}}

\begin{document}
\let\WriteBookmarks\relax
\def\floatpagepagefraction{1}
\def\textpagefraction{.001}

\shorttitle{How large must a common first increment be to make two knapsack hulls realizable?}
\shortauthors{P. Chaudhary and K. Khandelwal}

\title[mode=title]{\texorpdfstring{How large must a common first increment be\\to make two knapsack hulls realizable?}{\paperTitle}}

\author[1]{Prashant Chaudhary}[orcid=0009-0001-1980-109X]
\cormark[1]
\ead{prashant@prashantchaudhary.com}
\credit{Conceptualization, Methodology, Formal analysis, Software, Validation, Writing -- original draft, Writing -- review \& editing, Project administration}
\affiliation[1]{organization={Independent Researcher},
            city={Santa Clara},
            state={CA},
            country={USA}}

\author[2]{Kapil Khandelwal}[orcid=0000-0002-5748-6019]
\credit{Methodology, Formal analysis, Validation, Writing -- review \& editing}
\affiliation[2]{organization={Department of Civil and Environmental Engineering and Earth Sciences, University of Notre Dame},
            city={Notre Dame},
            state={IN},
            country={USA}}

\cortext[1]{Corresponding author}

\begin{abstract}
One set of items, evaluated at two knapsack capacities, gives two concave hulls of best value against item count. We prescribe the increments of both hulls, where the list at the larger capacity is never behind in a partial sum. Such a pair need not come from any set of items, but it does once a large enough common first increment is prepended to both lists. How large must it be? Let $p$ and $q$ be the original lengths at the larger and the smaller capacity, and measure in units of the total of the larger list. We prove that the worst case over all pairs of these lengths is $\frac q4(1-\frac qp)+O(\sqrt q)$ whenever $p\ge\frac{27}{11}q$. With $p$ unrestricted, it is $\frac q4+O(1)$. For $p=q$ the worst case lies between $\frac1{16}p$ and $\frac4{27}p$ to leading order. The explicit bound $\lceil\min(p,q)/4\rceil+1$ holds at all lengths. The lower bounds force many items larger than the difference of the capacities into one optimal set and compare it with an optimal set at the smaller capacity. The upper bounds come from explicit instances, whose cost we control by matching the surpluses of one list over the other to later deficits.
\end{abstract}


\maketitle
\hypersetup{pdfauthor={Prashant Chaudhary and Kapil Khandelwal},pdfsubject={Common hull increments of a knapsack at two capacities}}

\section{Introduction}\label{sec:intro}

Take the two lists
\[
 h=(18,18,15,14,14,14,14,14),\qquad \rho=(17,17,17).
\]
The first is never below the second in any partial sum, and the two tie at count three. The entries of the first add to $121$. Prepend $121$ to both. Can the results be the increments of the concave hull of best value against item count, for one binary knapsack at two capacities? They cannot. With $122$ in place of $121$ they still cannot. With $123$ they can, and so they can with every larger number (Theorem~\ref{thm:exact}).

\paragraph{Where the question comes from.}
One of us works in streaming advertising, where a break of $D$ seconds is filled from a pool of ads with bids and durations, and a sponsor spot sold in advance takes $D-R$ of those seconds and one of a limited number of slots. To study what the spot displaces, that author built synthetic pools and recorded, for each number of ads, the best revenue of the full break and of the shortened one. Capital rationing \citep{lorie1955three} has the same shape when the number of projects is limited too. A project committed before the others are chosen takes part of the budget and one of the places. In both settings one sees two curves of best value against count and can fairly ask whether any one pool of items produces them. Our companion paper \citep{chaudhary2026inverse} took up that question and found plausible pairs that no pool produces, whatever the two capacities.

There is a simple repair. Suppose one item fits either capacity and is worth more than every other. Its value is then the first increment of both curves. If it is high enough, any two concave curves in which the larger capacity stays ahead can follow it, for a pool and two capacities that we are free to choose. This paper asks how high the first value must be. In the opening example it is $123$.

The large item leaves no trace in the penalized comparison of the two capacities. Charge a penalty $c$ for each item we select, and let item $i$ have value $v_i$ and size $d_i$. The best payoff at capacity $C$ is
\[
 V_C(c)=\max_{S:\,\sum_{i\in S}d_i\le C}\ \sum_{i\in S}(v_i-c).
\]
With at most $K$ items at $D$ and $K-1$ at $R$, the Lagrangian relaxations of the two count limits at multiplier $c$ are $V_D(c)+cK$ and $V_R(c)+c(K-1)$ \citep{fisher1981lagrangian}. They differ by $V_D(c)-V_R(c)+c$, where the last $c$ is the price of the committed place. The relaxations see only the hulls, and the exact optima under a count limit can lie below them. Each $V_C$ is a sum of hinges $\pos{g-c}$, one for each increment $g$ of the concave hull of best value against item count. An increment common to both capacities cancels from $V_D-V_R$ at every penalty. So, for fixed tails, every admissible common increment gives the same penalized difference.

\paragraph{The question and the answer.}
Call a pair of positive nonincreasing rational lists \emph{dominant} if the list $h$ at $D$ is at least the list $\rho$ at $R$ in every partial sum. Dominance is necessary for one set of items to produce both lists, and it is not sufficient. Prepend the same number $X$ to both. We call $X$ \emph{admissible} if some instance realizes the new pair. Let $h$ have length $p$ and total $U$, and let $\rho$ have length $q$, before we prepend $X$. The total $U$ is the natural unit. Let $\alpha(h,\rho)$ be the infimum of the admissible $X$, and let $\beta(h,\rho)$ be the infimum of the $x$ for which every rational $X\ge x$ is admissible. Set
\[
 A_{p,q}=\sup_{h,\rho}\frac{\alpha(h,\rho)}U,\qquad
 B_{p,q}=\sup_{h,\rho}\frac{\beta(h,\rho)}U,
\]
with both suprema over the dominant pairs of lengths $p$ and $q$. Clearly $A_{p,q}\le B_{p,q}$. For a single pair the two infima can differ (Proposition~\ref{prop:gap}).

\begin{theorem}\label{thm:main}
Let $p,q\ge1$ and put $k=\min(p,q)$ and $s=\min(p,2q)$. Then, with an absolute implied constant,
\[
 \frac{s(2p-s)}{16p}-O(1)\ \le\ A_{p,q}\ \le\ B_{p,q}\ \le\
 \max\Bigl\{\frac{4k}{27},\,\frac{k(p-k)}{4p}\Bigr\}+4\sqrt k+6 .
\]
Moreover $B_{p,q}\le\lceil k/4\rceil+1$ for all $p$ and $q$.
\end{theorem}

The two sides have the same leading term once the list at $D$ is long enough.

\begin{corollary}\label{cor:main}
If $p\ge\frac{27}{11}q$, then $A_{p,q}$ and $B_{p,q}$ are both equal to
\[
 \frac q4\Bigl(1-\frac qp\Bigr)+O(\sqrt q).
\]
With $p$ unrestricted, $\sup_pA_{p,q}$ and $\sup_pB_{p,q}$ are both $\frac q4+O(1)$. For equal lengths,
\[
 \frac1{16}\le\liminf_{p\to\infty}\frac{A_{p,p}}p\le
 \limsup_{p\to\infty}\frac{B_{p,p}}p\le\frac4{27}.
\]
\end{corollary}
\begin{proof}
If $p\ge\frac{27}{11}q$, then $k=q$ and $s=2q$, so the lower term is $q(p-q)/(4p)$. The maximum in the upper bound is the same number, because $(1-q/p)/4\ge4/27$. The error terms are $O(\sqrt q)$. For the suprema over $p$, the bound $\lceil q/4\rceil+1$ holds at every $p$, and for $q\ge3$ and $p=q^2$ the lower bound is $\frac{q-1}4-O(1)$. For $p=q$ we have $s=k=p$.
\end{proof}

So the total $U$ is far from enough in general, and a quarter of the length of $\rho$, in units of $U$, always suffices up to lower-order terms. For long lists of any two lengths the leading terms differ by a factor of at most $64/27$, attained whenever $q\ge p$. Of the two upper bounds displayed in Theorem~\ref{thm:main}, the explicit one is the smaller for every $k\le1600$.

\paragraph{Method.}
The lower bound rests on one size comparison. In the opening example three items must be worth $X+36$ together at capacity $D$, and each of them turns out to be larger than $D-R$. If we remove two of them, the third fits $R$ with $D-R$ units to spare, and we can add items there. At $X=121$ the target at $R$ then forces every pair to be worth at least $106$. The three pairs add to at least $318$, but twice the required total is only $314$. For long lists we force more than $q/4$ such large items into one optimal set. Their pair sums give a first estimate. To reach the constant we compare that set with an optimal set at $R$, group by group, and show that unequal values save only a bounded amount. The last step uses the larger capacity a second time: a batch of nearly balanced exchanges that takes one more large item must miss $D$ (Section~\ref{sec:lower}).

For the upper bound we build an instance from a few heavy items, which we call blocks, and many light ones. The blocks stand in for selected positions of the two lists, and their total value is the main part of the cost of $X$. We choose the positions by matching each deficit of $h$ against $\rho$ to earlier surpluses. A pair inequality with constant $4/27$ then bounds the cost (Section~\ref{sec:upper}).

\paragraph{Related work.}
Our companion paper \citep{chaudhary2026inverse} fixes both hulls and asks whether they are realizable. What we add is a measure of how far a dominant pair can be from realizable, and its order of growth. Blair, and later Woeginger, studied the sensitivity of optimal solutions of knapsack problems at neighboring capacities \citep{blair1998sensitivity,woeginger1999}. We prescribe the best payoffs at both capacities for every penalty at once.

Inverse optimization usually adjusts parameters to make a given solution optimal \citep{ahuja2001inverse,heuberger2004inverse,chan2025inverse}, and inverse knapsack problems, including partial and integral variants, follow that pattern \citep{roland2013inverse,ley2025partial,ley2026integral}. The inverse optimal value problem prescribes a value \citep{ahmed2005inverse}, and inverse-parametric knapsack asks for the parameter at which a given instance reaches a target \citep{burkard1995inverse}. In our problem the items and the capacities are all free. Blair and Jeroslow characterized the value functions of integer programs with the constraint matrix and objective free \citep{blair1982value,blair1984constructive}, and \citet{gilmore1966theory} described the unbounded knapsack function of the capacity. The argument of those functions is the right-hand side. Ours is a penalty in the objective, as in parametric knapsack \citep{giudici2017approximation,nemesch2025survey}, with the item count as its coefficient. The cardinality constraint itself is treated in \citet{caprara2000approximation}.

\section{Setting and tools}\label{sec:setting}

\paragraph{Instances.} An \emph{instance} is a finite set of items, item $i$ with value $v_i\in\Q_{\ge0}$ and size $d_i\in\N_{\ge1}$, together with integer capacities $0\le R<D$. For a set $S$ of items write $v(S)$ and $d(S)$ for its total value and size. The set \emph{fits} $C$ if $d(S)\le C$. We give items as (value, size).

\paragraph{Hulls.} For $C\in\{D,R\}$ let $\phi_C(n)$ be the largest value of a set of exactly $n$ items that fits $C$. The feasible counts form an interval starting at zero. Let $b_C$ be the least count at which $\phi_C$ attains its maximum, and let $\hat\phi_C$ be the least concave majorant of the points $(n,\phi_C(n))$ with $0\le n\le b_C$. Its increments $\hat\phi_C(n)-\hat\phi_C(n-1)$ for $1\le n\le b_C$ are positive and nonincreasing. A pair of positive nonincreasing rational lists is \emph{realizable} if some instance has the first as its increments at $D$ and the second as its increments at $R$.

\begin{lemma}\label{lem:hinge}
Let $g$ be the list of increments at $C$. Then $V_C(c)=\sum_i\pos{g_i-c}$ for every $c\ge0$. The largest value of an item that fits $C$ is $g_1$ if $g$ is nonempty.
\end{lemma}
\begin{proof}
Grouping sets by their count gives $V_C(c)=\max_n[\phi_C(n)-cn]$. Counts above $b_C$ do not help, since $c\ge0$. A linear function attains its maximum over the hull at a vertex, and every vertex is a point of $\phi_C$. Hence $V_C(c)=\max_{n\le b_C}[\hat\phi_C(n)-cn]$, which takes exactly the increments above $c$. For the second claim, every item of a feasible set fits alone, so $\phi_C(n)\le n\phi_C(1)$. The first slope of the majorant is therefore $\phi_C(1)$.
\end{proof}

The companion paper works with the maximum over the hull that appears in this proof \citep[Section~2]{chaudhary2026inverse}. In particular $V_C$ determines the list of increments, since its slope rises by one at each of them, counted with multiplicity. Every set that fits $R$ fits $D$, so $V_D\ge V_R$. By the Tomi\'c--Weyl theorem \citep[Ch.~4]{marshall2011inequalities} this says that the increments at $D$ are at least those at $R$ in every partial sum, with zeros appended to the shorter list. This is the dominance of the introduction. It is weak submajorization, or increasing convex order for the associated measures \citep[Ch.~4.A]{shaked2007stochastic}.

\paragraph{The target.}
Fix a dominant pair of positive nonincreasing rational lists $h=(h_1,\dots,h_p)$ and $\rho=(\rho_1,\dots,\rho_q)$ with $p,q\ge1$. Extend both by zeros and put
\[
 H_j=\sum_{i\le j}h_i,\qquad P_j=\sum_{i\le j}\rho_i,\qquad U=H_p .
\]
Thus $P_j\le H_j\le U$ for all $j\ge0$. Prepend a rational $X\ge h_1$ to both lists. The resulting hulls, which we call the \emph{targets}, are zero at count zero and equal to
\[
 X+H_{j}\ \text{ at $D$}\qquad\text{and}\qquad X+P_{j}\ \text{ at $R$}
\]
at count $j+1$. The number $X$ is admissible if some instance realizes them. This holds precisely when every feasible set obeys the target at its count and capacity, and every vertex of each target is attained. Indeed concavity then gives equality between vertices, and the targets increase strictly up to the counts $p+1$ and $q+1$. We call a set that attains a vertex a \emph{witness}, and a \emph{terminal witness} if the vertex is the last one. We write $(u)^n$ for $n$ copies of $u$.

The next lemma lets us lengthen the lists. It is used once, at the end of Section~\ref{sec:lower}.

\begin{lemma}\label{lem:shift}
Let $p'\ge p$ and $q'\ge q$. Pad $h$ and $\rho$ with zeros to these lengths and add a rational $\gamma>0$ to every entry. If $H_p>P_q$, the new pair $(h^\gamma,\rho^\gamma)$ is dominant for all small $\gamma$, and $\alpha(h^\gamma,\rho^\gamma)\ge\alpha(h,\rho)+\gamma$.
\end{lemma}
\begin{proof}
For $j\le\min(p',q')$ both partial sums grow by $j\gamma$. Beyond that count a violation is possible only for $j>p'$, where the sums are $U+p'\gamma$ and at most $P_q+q'\gamma$. The first is larger for small $\gamma$.

Take an instance that realizes the new pair with $X+\gamma$ prepended, and replace each item value $v$ by $\pos{v-\gamma}$. An item contributes a positive amount to the payoff at penalty $c$ after the change exactly when it did so at penalty $c+\gamma$ before, and the amount is the same. So the new $V_C(c)$ is the old $V_C(c+\gamma)$ at both capacities. By Lemma~\ref{lem:hinge} every increment drops by $\gamma$ and the padded entries vanish. What remains is $(h,\rho)$ with $X$ prepended, so $X$ is admissible for it.
\end{proof}

\section{Large items, and the opening example}\label{sec:counting}

Write $L=D-R$. Call an item \emph{short} if its size is at most $L$ and \emph{long} otherwise. If we remove two long items from a set that fits $D$, the rest has size less than $D-2L=R-L$. It can then take any disjoint set of size at most $L$ and still fit $R$. The same size comparison underlies \citet[Lemma~3.1(c)]{chaudhary2026inverse}. Here the cutoff is $D-R$ and the destination is $R$. What we add is a count of how many such pairs one optimal set must contain, and what they cost together.

\subsection{Two levels against one}
Take integers $m\ge2$, $u\ge1$ and $n\ge1$, put $q=m+u$, and choose rationals $a>r>b>c>0$ with $ma+ub=qr$. Consider
\begin{equation}\label{eq:family}
 h=\bigl((a)^m,(b)^u,(c)^n\bigr),\qquad \rho=(r)^q,\qquad N=nc>qa .
\end{equation}
The pair is dominant, and the partial sums agree at count $q$. So $p=q+n$ and $U=qr+N$.

Let $X$ be admissible and fix an instance that realizes the targets. We use four objects from it.
\begin{itemize}
\item $W$ is a terminal witness at $D$. It has $q+n+1$ items worth $X+qr+N$.
\item $Y$ is a terminal witness at $R$. It has $q+1$ items worth $X+qr$.
\item $Z$ is a witness at $D$ with $m+1$ items worth $X+ma$. It exists because $a>b$.
\item $x$ is an item of value $X$ that fits $R$.
\end{itemize}
Comparing each of the first three sets with the same set less one item shows that every item of $W$, $Y$ and $Z$ is worth at least $c$, $r$ and $a$, respectively.

\begin{lemma}\label{lem:basic}
\begin{enumerate}[label=(\alph*)]
\item Every short item worth more than $c$ belongs to $Y$.
\item Every short item other than $x$ is worth at most $a$.
\item Every subset of $W$ worth less than $N$ has size less than $L$. In particular every long item of $W$ is worth at least $N$.
\end{enumerate}
\end{lemma}
\begin{proof}
At penalty $c$ the best payoffs at $D$ and $R$ agree, since $ma+ub=qr$, and $Y$ attains the one at $R$. A short item worth more than $c$ outside $Y$ could join $Y$ at $D$ and improve the payoff there. This proves (a). A short item fits $D$ together with $x$, and two items are worth at most $X+a$. For (c), removing the subset from $W$ leaves more than $X+qr$. The rest does not fit $R$, so the subset has size less than $D-R$.
\end{proof}

\begin{lemma}\label{lem:count}
Let $C$ be the set of items of $W$ worth exactly $c$ and put $j=n-|C|$. There are disjoint sets $B$ and $K$ with $W=B\cup K\cup C$ such that, with $E=|B|$, the following hold.
\begin{enumerate}[label=(\roman*)]
\item We have $0\le j\le E-1$ and $|K|=q+1-E+j$. The set $K$ consists of short items of $Y$ other than $x$, each worth between $r$ and $a$. Moreover $d(K)<L$ and $v(K)\le qr-(E-1-j)b$.
\item If $W$ has a long item, then $B$ is the set of all its long items, and
\begin{equation}\label{eq:price}
 X\ge EN-(E-1)r+j(r-c).
\end{equation}
Otherwise $B=\{x\}$.
\item If $E\le q$, then $K$ contains all short items of $Y$ and all short items of $Z$, except possibly $x$. Those in $Z$ are worth exactly $a$.
\item Let $t$ be the number of long items of $Z$, and suppose that $E\le q$ and
\begin{equation}\label{eq:pairtest}
 \bigl(n-\max(1,j)\bigr)c-ub>2\mu,\qquad \mu=Ea-(E-1-j)b-jc .
\end{equation}
Then any two long items of $Z$ are worth together more than $2\mu\ge2a$. The item $x$ is not a short item of $Z$. We have
\begin{equation}\label{eq:t}
 t\ge m+1-(E-1-j)\frac mu ,
\end{equation}
and any two long items of $Z$ outside $B$ are worth together at least
\begin{equation}\label{eq:pair}
 N+(t-E)r+u(r-b)+j(r-c).
\end{equation}
\end{enumerate}
\end{lemma}
\begin{proof}
\emph{(i) and (ii).} If $j<0$, removing $n+1$ items worth $c$ from $W$ would leave $q$ items worth $X+qr-c$. The target at that count is $X+qr-b$. So $j\ge0$. Let $K$ consist of the short items of $W$ outside $C$ other than $x$. By Lemma~\ref{lem:basic} they lie in $Y$ and are worth between $r$ and $a$. At most $q$ of them together are worth at most $qa<N$ and have size less than $L$, so they fit $D$ beside $x$. If $|K|\ge q$, any $q$ of them are worth at most $H_q=qr$ in total, hence exactly $r$ each. This excludes $|K|=q+1$, since then $K=Y$ and $X+qr=(q+1)r$, whereas $X\ge a>r$. So $|K|\le q$.

If $W$ has a long item, then $x$ is not a short item of $W$, since the two would be worth at least $X+N>X+a$. Let $B$ be the set of long items. If all items of $W$ are short, then $q+n+1\le|K|+|C|+1$, with $x\in W$ if equality holds. Since $|K|\le q$ and $|C|\le n$, equality does hold, and $B=\{x\}$. In both cases $W$ is the disjoint union of $B,K,C$, and counting gives $|K|=q+1-E+j$. As $|K|\le q$, we get $j\le E-1$. The bound on $v(K)$ is the target at $D$ for $\{x\}\cup K$, because the last $E-1-j$ of the first $q$ entries of $h$ are worth at least $b$ each. If $B$ consists of long items, then $v(B)\ge EN$, and
\[
 X+qr+N=v(W)\ge EN+(q+1-E+j)r+(n-j)c
\]
rearranges to \eqref{eq:price}.

\emph{(iii).} Let $y\ne x$ be a short item of $Y$ outside $K$. It is worth at least $r>c$ and is not in $W$. Replace $C$ by $y$ in $W$. The new set has $q+2+j$ items worth $X+qr+jc+v_y$, and the target at that count is $X+qr+(j+1)c$, since $j+1\le E\le q<n$ by $nc>qa$. So the new set does not fit $D$, and $d_y>d(C)$. Now replace $y$ by $C$ in $Y$. The result fits $R$. It is worth more than $X+qr$, since $v_y\le a$ and
\[
 v(C)=N-jc>qa-(q-1)c>a .
\]
This is a contradiction. A short item of $Z$ other than $x$ is worth at least $a>c$, so it lies in $Y$ and hence in $K$. It is worth at most $a$.

\emph{(iv).} Remove two long items from $Z$ and add $n-\max(1,j)$ items of $C$. These are worth less than $N$ and so have size less than $L$. They are not in $Z$, since $c<a$. The result fits $R$ and is worth at most $X+qr$. So the two items are worth at least $ma-qr+(n-\max(1,j))c$, which exceeds $2\mu$ by \eqref{eq:pairtest}. Also $\mu\ge a$.

Suppose $x$ is a short item of $Z$. By Lemma~\ref{lem:basic}(a) it is in $Y$. The other $q$ items of $Y$ are worth $qr$ in total and at least $r$ each, so all are worth $r$. By (iii) $Z$ has no other short item. Its other $m\ge2$ items are long and worth $ma$ in total, hence $a$ each. Two of them are worth only $2a$, a contradiction.

Hence $Z$ has exactly $m+1-t$ short items, all of them in $K$ and worth $a$. Comparing with (i),
\[
 (q+1-E+j)r+(m+1-t)(a-r)\le v(K)\le qr-(E-1-j)b .
\]
So $(m+1-t)(a-r)\le(E-1-j)(r-b)$. Since $m(a-r)=u(r-b)$, this is \eqref{eq:t}.

For the last claim let $z$ be a long item of $Z$ outside $B$. It is not in $W$. If $d_z\le d(K\cup C)$, then $B\cup\{z\}$ fits $D$, and so $v_z\le X+H_E-v(B)$. As
\[
 v(B)=X+qr+jc-v(K)\ge X+(E-1-j)b+jc,
\]
this gives $v_z\le\mu$. By the first claim at most one long item of $Z$ outside $B$ can be so small. Hence two such items have total size greater than $L+d(K\cup C)$. Remove them from $Z$ and add the items of $K\cup C$ that are not in $Z$. The result fits $R$. The added items are $C$ and $|K|-(m+1-t)=u+t-E+j$ items of $K$, so the pair is worth at least
\[
 ma-qr+(n-j)c+(u+t-E+j)r=N+(t-E)r+u(r-b)+j(r-c). \qedhere
\]
\end{proof}

\subsection{An exact threshold}
The case $m=2$, $u=1$ explains the opening example.

\begin{theorem}\label{thm:exact}
Let $a>r>b>c>0$ be rational with $2a+b=3r$, and let $N=nc\ge2(a+r)$. For
\[
 h=\bigl(a,a,b,(c)^n\bigr),\qquad\rho=(r,r,r)
\]
the admissible increments are exactly the rational $X\ge\frac32N+a$.
\end{theorem}
\begin{proof}
Put $X_0=\frac32N+a$. Suppose $X<X_0$ is admissible. Here $r>2a/3$, since $b>0$, so $N\ge2(a+r)>3a$ and Lemma~\ref{lem:count} applies. If $E\ge2$, then $W$ has a long item and \eqref{eq:price} gives $X\ge N+(E-1)(N-r)\ge2N-r\ge X_0$. So $E=1$ and $j=0$. Then $\mu=a$, and \eqref{eq:pairtest} holds since $N-c-b\ge2a+2r-c-b>2a$. By \eqref{eq:t} all three items of $Z$ are long.

Now $|K|=3$ and $3r\le v(K)\le3r$, so the single item of $B$ is worth $X$. It is not in $Z$, since the other two items of $Z$ would be worth only $2a$. Each pair of items of $Z$ is therefore worth at least $N+2r+(r-b)=N+2a$ by \eqref{eq:pair}. Adding the three pairs gives $2(X+2a)\ge3(N+2a)$, which is $X\ge X_0$.

Conversely let $X\ge X_0$. Put $\ell=2n+4$, $D=3\ell$, $R=2\ell+4$ and $z=(X+2a)/3$, and take the items
\[
\begin{array}{c|cccc}
 \text{number}&1&3&n&3\\ \hline
 \text{value}& X&r&c&z\\
 \text{size}& R-3&1&2&\ell
\end{array}
\]
Let $Q$ be the set of the $n+3$ items worth $r$ or $c$. It has size $2n+3$. The item worth $X$ does not fit $D$ together with an item worth $z$. With the three items worth $r$ it fills $R$, and with all of $Q$ it fills $D$. The best values in $Q$ by count never exceed the partial sums of $h$, and they agree with them from count three on. This gives every bound for the sets that contain the item worth $X$, and it attains every vertex except the one at $D$ with three items. Three items worth $z$ fill $D$ and are worth $X+2a$, which is that vertex.

It remains to check the other sets. A subset of $Q$ is worth at most $U<X$, since $X_0-U=\frac N2+a-3r\ge2(a-r)$. Three items worth $z$ do not fit $R$. At $D$, one or two of them are worth at most $2z\le X$, since $X\ge4a$, and $i$ further items from $Q$ add at most $H_i$. At $R$, two of them leave room for four units of size, hence for at most three items of $Q$, which add at most $r$ each. One item worth $z$ with any subset of $Q$ is worth at most $z+U\le X+3r$, since $z\le X-N$, and a subset with $i\le3$ items adds at most $ir$.
\end{proof}

For $(a,r,b,c)=(18,17,15,14)$ and $n=5$ we have $N=70=2(a+r)$ and the threshold is $105+18=123$, while $U=121$. For the same four values and general $n$ the threshold exceeds $U$ by $7n-33$, and its ratio to $U$ increases to $3/2$.

\subsection{Two thresholds}
The admissible increments need not form a ray.

\begin{proposition}\label{prop:gap}
For $h=(2,2,2)$ and $\rho=(1,1,1)$ the increment $X=3$ is admissible and no $X$ with $3<X<4$ is. Hence $\alpha(h,\rho)\le3<4\le\beta(h,\rho)$.
\end{proposition}
\begin{proof}
For $X=3$ take $R=8$, $D=17$, one item $(3,8)$, three items $(2,3)$ and two items $(1,1)$. Checking all sets gives both targets.

Let $3<X<4$ be admissible, and fix an instance that realizes the targets. Let $W$ and $Y$ be terminal witnesses at $D$ and $R$, with four items worth $X+6$ and $X+3$, and let $x$ be an item worth $X$ that fits $R$. No item that fits $D$ is worth more than $X$, by Lemma~\ref{lem:hinge}. So every three items of $W$ are worth at least $6>X+2$ and miss $R$. Hence every item of $W$ has size less than $L$, and each of them other than $x$ fits $D$ beside $x$ and is worth at most $2$. As $X+6>8$, we get $x\in W$, and the other three items of $W$ are worth $2$ each. Call their set $S$.

Suppose $x\in Y$. The other three items of $Y$ are worth at least $1$ each, since the target at $R$ grows by $1$ per item, and so exactly $1$. For $s\in S$ the pair $\{x,s\}$ is worth $X+2>X+1$ and misses $R$, while $x$ and its three companions fit $R$. So the three companions have total size less than $d_s$. Replacing one item of $S$ in $W$ by these three gives six items that fit $D$ and are worth $X+7>X+6$, a contradiction. Suppose $x\notin Y$. Then $S$ misses $R$, so $d_x<L$, and $Y\cup\{x\}$ fits $D$. It is worth $2X+3>X+6$, again a contradiction.
\end{proof}

\section{The lower bound}\label{sec:lower}

\begin{theorem}\label{thm:lower}
For $p,q\ge1$ and $s=\min(p,2q)$, with an absolute implied constant,
\[
 A_{p,q}\ge\frac{s(2p-s)}{16p}-O(1).
\]
\end{theorem}

For even $q\ge16$ and $n\ge q+1$ take the lists \eqref{eq:family} with $m=u=q/2$ and
\[
 c=1,\qquad b=1+\varepsilon,\qquad r=1+2\varepsilon,\qquad a=1+3\varepsilon,\qquad \varepsilon=q^{-4}.
\]
Here $N=n>qa$. Nearly all of the proof goes into the following estimate for this family.

\begin{proposition}\label{prop:family}
Every admissible $X$ for these lists satisfies $X/n\ge q/4-O(1)$, uniformly in $n$.
\end{proposition}

Fix an admissible $X$ and put $\xi=q/4-X/n$. We bound $\xi$ from above, so we may assume $\xi>3$. We use the notation of Lemma~\ref{lem:count}. Let $S$ be the set of long items of $Z$, so that $t=|S|$. Set $\nu=|C|=n-j$, $F=E-j\ge1$ and $\lambda=q/4-E$. Table~\ref{tab:sets} collects the sets we use.

The proof has five steps. The first two force many long items into $S$ and give a crude estimate, which settles the case of bounded $e$. The next two compare $S$ with $B'$ by exchanging groups of items of nearly equal value, and show that few values in $S$ fall much below $\nu$. The last uses the capacity $D$ a second time. A batch of nearly balanced exchanges that takes one more long item must miss $D$, and this bounds the total shortfall by a constant.

\subsection{Counting the long items}
We first check the hypotheses of Lemma~\ref{lem:count}(iv). If $W$ has a long item, then \eqref{eq:price} gives $X\ge En-(E-1)r$. Were $E>q/4$, this would give $X/n\ge q/4-qr/(4n)>q/4-1$, contrary to $\xi>3$. If $W$ has no long item, then $E=1$. So $\lambda\ge0$ in both cases and $j\le E-1<n/4$, whence $\nu\ge\frac34n$. In \eqref{eq:pairtest} we have $\mu\le1+3q\varepsilon$, and the left side is at least $q+1-\frac q4-\frac q2(1+\varepsilon)>2\mu$.

\emph{The item $x$ is long.} Suppose it is short. Then it belongs to $Y$, and the other $q$ items of $Y$ are worth exactly $r$. By Lemma~\ref{lem:count}(iii) and (iv), $Z$ has no short item, so $t=m+1$. The items of $Z$ in $B$ are worth at least $n$ each, since $x\notin Z$. Any two of the others are worth at least $n$ together, by \eqref{eq:pair}, and there are at least $m+1-E\ge2$ of them. Hence $X+ma=v(Z)\ge(m+1)n/2$ and $X/n>q/4-1$, a contradiction.

So $W$ has a long item, $B$ consists of the $E$ long items of $W$, and $K$ is the set of all short items of $Y$. By \eqref{eq:t},
\begin{equation}\label{eq:tlower}
 t\ge m+2-F=\tfrac q4+\lambda+j+2 .
\end{equation}
The $m+1-t$ short items of $Z$ are worth $a$ each, so
\begin{equation}\label{eq:vS}
 v(S)=X+(t-1)a .
\end{equation}

\begin{table}[t]
\centering\small
\begin{tabular}{@{}lp{0.78\textwidth}@{}}
\hline
$W$, $Y$, $Z$, $x$ & terminal witnesses at $D$ and $R$, a witness at $D$ with $m+1$ items, an item worth $X$ (Section~\ref{sec:counting})\\
$B$, $K$, $C$ & long items of $W$, its short items other than $x$ and the $c$ items, its items worth $c$ (Lemma~\ref{lem:count})\\
$S$ & long items of $Z$; $t=|S|$\\
$T$, $B'$ & $T=Y$ and $B'$ its long items if $d(C)\le L$; otherwise $T=W\setminus C$ and $B'=B$\\
$e$, $f$ & $e=|B'\setminus S|$, $f=|S\cap B'|$\\
\hline
\end{tabular}
\caption{Sets in the proof of Proposition~\ref{prop:family}.}\label{tab:sets}
\end{table}

\subsection{A first estimate}
\emph{The set $B'$.} We compare $S$ with the long items of a terminal witness. If $d(C)\le L$, let $B'$ be the set of long items of $Y$. We call this the first case. Otherwise let $B'=B$. In this second case $j=0$, because a subset of $W$ worth less than $n$ has size less than $L$. Let $T=Y$ in the first case and $T=W\setminus C$ in the second. In both cases $T$ is the disjoint union of $K$ and $B'$, fits $R$, has $q+1$ items and is worth $X+qr$, and
\begin{equation}\label{eq:Bprime}
 |B'|=F,\qquad v(B')=X+qr-v(K)=X+F-1+O(q\varepsilon),
\end{equation}
and every item of $B'$ is worth at least $\nu$. In the first case this holds because deleting a long item from $Y$ leaves room for all of $C$ at $R$. In the second each item is worth at least $n$. We also have
\begin{equation}\label{eq:sizes}
 d(C)\le\frac{\nu L}{\nu-1},\qquad d(S)-d(B')\le4L .
\end{equation}
In the first case the first bound is clear. In the second each subset of $n-1$ items of $C$ has size less than $L$, and averaging gives the first bound. For the second bound, $d(S)\le D$. In the first case $d(Y)+d(C)>R$, since $Y\cup C$ is worth more than $X+qr$, so $d(B')=d(Y)-d(K)>R-2L$. In the second case $d(W)>R$, so $d(B')>R-d(K)-d(C)\ge R-3L$.

\emph{Common items worth less than $n$.} Let $f=|S\cap B'|$ and $e=F-f$, and let $f_0$ be the number of items of $S\cap B'$ worth less than $n$. We claim that
\begin{equation}\label{eq:cheap}
 \lambda\ge\tfrac34(j+f_0)\qquad\text{if } f_0>0 .
\end{equation}
Such items occur only in the first case. Let $y$ be one of them and let $w\in B\setminus Y$. Replacing $y$ by $w$ in $Y$ gives $q+1$ items worth more than $X+qr$, which is the target at $D$ at that count. So the result does not fit $D$, and $d_w-d_y>L$. The item $y$ is not in $W$, since it is long and worth less than $n$. So replacing $w$ by $y$ in $W$ gives a set that fits $R$, and $v_w-v_y\ge n$. Hence $v_w\ge n+\nu$. At most $F-f_0$ items of $B$ lie in $Y$, because items of $B$ are worth at least $n$. So there are at least $E-F+f_0=j+f_0$ such $w$, and counting the value of $W$ as in \eqref{eq:price} gives
\[
 X\ge En+(j+f_0)\nu-(E-1)r .
\]
We divide by $n$ and use $\xi>3$ and $(E-1)r<n$. This proves \eqref{eq:cheap}.

\emph{Pairs.} Any two items of $S\setminus B$ are worth at least $n+t-E$ together by \eqref{eq:pair}, and each item of $B$ is worth at least $n>\frac12(n+t-E)$. Averaging over pairs in $S\setminus B'$ gives
\[
 v(S\setminus B')\ge\tfrac12(t-f)(n+t-E)-n,
\]
where the last term covers the case of a single item outside $B$. The items of $S\cap B'$ are worth at least $nf-jf_0$ in total. With \eqref{eq:vS} and $(t-1)a<n$ we obtain
\[
 \frac Xn\ge\frac{t+f}2-2+\frac{(t-f)(t-E)-2jf_0}{2n}.
\]
The last numerator is nonnegative. Indeed \eqref{eq:tlower} gives $t-f\ge t-F\ge2\lambda$ and $t-E\ge2\lambda$, and if $f_0>0$ then $4\lambda^2\ge\frac94(j+f_0)^2\ge2jf_0$ by \eqref{eq:cheap}. Since $t+f\ge m+2-F+f=m+2-e$, this proves
\begin{equation}\label{eq:first}
 \xi\le\tfrac12e+1 .
\end{equation}
In particular $e>0$. The estimate settles the proposition when $e$ is bounded.

\subsection{Exchanging groups}
Let $w_i$ be the values of the $e$ items of $B'\setminus S$ and $z_i$ those of the items of $S\setminus B'$, all divided by $\nu$. Thus $w_i\ge1$. Put
\[
 \omega=\sum_iw_i,\qquad \Delta=\sum_iz_i-\omega .
\]
By \eqref{eq:vS} and \eqref{eq:Bprime}, $\nu\Delta=t-F+O(q\varepsilon)$. Here $2\le t-F\le q/2<\nu$ by \eqref{eq:tlower}, so $0\le\Delta\le2$. Moreover
\begin{equation}\label{eq:normal}
 \frac X\nu\le\frac q4-\xi+\frac j3+O(1),
\end{equation}
because $n/\nu\le1+4j/(3n)$ and $q<n$. All implied constants are absolute.

\begin{lemma}\label{lem:groups}
Let $I$ be a set of items of $B'\setminus S$ and $J$ a set of items of $S\setminus B'$, and let $g$ be the value of $I$ less that of $J$, divided by $\nu$. If $0\le g<1$, then $d(I)-d(J)\le(g+3/\nu)L$.
\end{lemma}
\begin{proof}
Let $C_g$ be the set of the $\lfloor g\nu\rfloor+1$ lightest items of $C$. In the first case take $Y$, remove $I$, and add $J$ and $C_g$. The added items are not in $Y$, since those of $J$ are long and outside $B'$ and those of $C$ are worth less than $r$. The result is worth more than $X+qr$ and does not fit $R$, so $d(I)-d(J)<d(C_g)$. In the second case do the same with $T=W\setminus C$. Finally, by \eqref{eq:sizes},
\[
 d(C_g)\le\frac{g\nu+1}\nu\,d(C)\le\frac{g\nu+1}{\nu-1}L\le\Bigl(g+\frac3\nu\Bigr)L. \qedhere
\]
\end{proof}

\subsection{Small values are rare}\label{sec:small}
Fix $0<\eta<1$. Call $z_i$ \emph{small} if $z_i<1-\eta$, and let $\sigma$ be the sum of the small $z_i$. We claim that
\begin{equation}\label{eq:small}
 \sigma\le\Delta+\Bigl(1+\frac5{\eta^2}\Bigr)\frac\omega e .
\end{equation}

\emph{Forming the groups.} Suppose $\sigma>\Delta$. Put all $z_i$ that are not small into one group, and give it the fewest largest $w_i$ whose sum is at least theirs. By averaging this takes at most $\lceil e(\omega+\Delta-\sigma)/\omega\rceil$ of the $w_i$. If all $z_i$ are small, omit this group. Each remaining $w_i$ starts a group of its own, and there are at least $e(\sigma-\Delta)/\omega-1$ of these.

Process the first group and then the single ones. Let $g$ be the difference between the two sides of the current group. While $g\ge1$, add an unused small $z_i$ to it. This keeps $g>0$. There is always an unused one, because the $z_i$ exceed the $w_i$ by $\Delta\ge0$ in total and every finished group has $g\ge0$. Every group ends with $g<1$. A single group starts with $g\ge1$, so it receives at least one small value and ends with $g>\eta$.

\emph{Comparing sizes.} Let $J_0$ be the set of items of the unused $z_i$, and let $G$ be the sum of the final differences. The $z_i$ of $J_0$ add to $\Delta+G$. All these items are long. Lemma~\ref{lem:groups}, summed over at most $e$ groups, and \eqref{eq:sizes} give
\[
 4L\ge d(S)-d(B')\ge|J_0|L-\Bigl(G+\frac{3e}\nu\Bigr)L .
\]
As $e\le q/4<\nu/3$, it follows that $\sum_{J_0}(1-z_i)\le|J_0|-G\le5$. The left side is at least $\eta\sum_{J_0}z_i\ge\eta G\ge\eta^2\bigl(e(\sigma-\Delta)/\omega-1\bigr)$. This proves \eqref{eq:small}.

\subsection{A second exchange}
Put
\[
 \zeta=\sum_i\pos{1-z_i},\qquad \chi=\omega-e=\sum_i(w_i-1)\ge0 .
\]
The common items are worth at least $\nu$ each, so $v(S)\ge\nu(t-\zeta)$ and $v(B')\ge\nu(f+\omega)$. With \eqref{eq:vS}, \eqref{eq:Bprime}, \eqref{eq:normal}, \eqref{eq:tlower} and $f=\frac q4-\lambda-j-e$ this gives
\begin{equation}\label{eq:deficit}
 \zeta\ge\xi+\lambda+\tfrac23j-O(1),\qquad
 \chi\le\lambda+\tfrac43j-\xi+O(1),
\end{equation}
and in particular $\xi\le\zeta-\frac12\chi+O(1)$. We show that
\begin{equation}\label{eq:goal}
 \zeta\le O(1)+\Bigl(\frac6{19}+O\Bigl(\frac1e\Bigr)\Bigr)\chi .
\end{equation}

\emph{Groups at cutoff one.} Run the grouping of Section~\ref{sec:small} with \emph{small} meaning $z_i<1$. At most one $z_i$ is below $\frac12$, since two items of $S\setminus B$ are worth at least $n\ge\nu$ together and each item of $B$ is worth at least $n$. So if the small values add to at most $\Delta$, there are at most $1+2\Delta\le5$ of them, and $\zeta\le5$. Otherwise the argument there applies unchanged, since adding a value below $1$ to a difference of at least $1$ keeps it positive. It gives a set $J_0$ of unused items, all with $z_i<1$, and final differences adding to $G$, with
\begin{equation}\label{eq:unused}
 \sum_{i\in J_0}(1-z_i)\le|J_0|-G\le5 .
\end{equation}

\emph{Good groups.} Call a single group \emph{good} if its $w_i$ is at most $\frac54$ and the first value it receives is at least $\frac34$. A good group receives exactly one value $z_i$, and $1-z_i\le w_i-z_i\le\frac12$, which is its final difference. Collect the good groups into bundles in any order, and close a bundle as soon as its differences add to at least $\frac18$. A closed bundle then has total difference at most $\frac58$. By \eqref{eq:unused}, at most $20$ items of $J_0$ have $z_i\le\frac34$. Match as many closed bundles as possible to distinct items of $J_0$ with $z_i>\frac34$, and let $b$ be the number matched.

Take a matched bundle. In $T$, replace the items of its $w_i$ by the items of its $z_i$ and by its matched item. This adds one item and adds value more than $\nu(\frac34-\frac58)>1$. At count $q+2$ the target at $D$ exceeds the value of $T$ by $c=1$. So the new set misses $D$, while $T$ fits $R$, and the added items are larger than the removed ones by more than $L$ in total. In the comparison of sizes of Section~\ref{sec:small} we may use this bound for each matched bundle, in place of Lemma~\ref{lem:groups} for its groups and $L$ for its matched item. Each matched bundle gains at least $\frac18$, so $|J_0|-G+\frac b8\le5$, and $b\le40$ because $|J_0|\ge G$. If every closed bundle is matched, the differences of the good groups add to less than $40\cdot\frac58+\frac18<26$. Otherwise every item of $J_0$ with $z_i>\frac34$ is matched, so $|J_0|\le60$ and $G\le60$ by \eqref{eq:unused}. In both cases the good groups contribute at most $60$ to $\zeta$.

\emph{The other values.} Let $M$ be the number of $z_i$ below $\frac{19}{20}$. All but at most one of them are at least $\frac12$, so \eqref{eq:small} with $\eta=\frac1{20}$ gives $M\le1+2\sigma=O(1+\chi/e)$, as $\omega=e+\chi$. Every other $z_i<1$ has $1-z_i\le z_i/19$. Such a value lies in $J_0$, in a good group, in the first group, or in a single group that is not good. The first group receives values adding to less than its smallest $w_i$, by the choice of the fewest largest, so to at most $1+\chi$. A single group receives less than its $w_i$. If $w_i>\frac54$, this is at most $5(w_i-1)$, and these groups receive at most $5\chi$ in all. Each remaining single group receives a first value below $\frac34$. So there are at most $M$ of them, and each receives at most $\frac54$. With \eqref{eq:unused} and the good groups,
\[
 \zeta\le65+M+\frac{1+6\chi+\frac54M}{19},
\]
which is \eqref{eq:goal}.

\begin{proof}[Proof of Proposition~\ref{prop:family}]
By \eqref{eq:first} we may assume that $e$ exceeds a suitable absolute constant. Then \eqref{eq:goal} gives $\zeta\le O(1)+\frac12\chi$, and $\xi\le\zeta-\frac12\chi+O(1)=O(1)$ by \eqref{eq:deficit}.
\end{proof}

\begin{proof}[Proof of Theorem~\ref{thm:lower}]
Let $q_0$ be the largest even integer with $q_0\le q$ and $2q_0\le p-1$. Then $q_0=s/2+O(1)$. The claim is trivial if $s$ is bounded, because $A_{p,q}\ge0$, so we may assume $q_0\ge16$. Take the lists above with $q_0$ in place of $q$ and $n=p-q_0\ge q_0+1$. The first has length $p$ and total $U=q_0r+n\le p+1$. Proposition~\ref{prop:family} gives
\[
 \frac{\alpha(h,\rho)}U\ge\frac{p-q_0}{p+1}\Bigl(\frac{q_0}4-O(1)\Bigr)=\frac{s(2p-s)}{16p}-O(1).
\]
Indeed $z(p-z)/(4p)$ changes by at most $\frac14$ per unit of $z\le p/2$, and the factor $p/(p+1)$ costs less than $1$.
If $q>q_0$, pad the second list to length $q$ and add $\gamma$ to all entries as in Lemma~\ref{lem:shift}. This is possible since $U-P_{q_0}=n>0$. As $\gamma\to0$ the total of the first list tends to $U$, and the bound carries over to lengths $p,q$.
\end{proof}

\section{The upper bounds}\label{sec:upper}

Throughout this section $k=\min(p,q)$. We first describe one construction with free parameters. Two choices of the parameters then give the two bounds of Theorem~\ref{thm:main}.

\subsection{Blocks and light items}
The instance has $e$ heavy items, the \emph{blocks}, with rational values $y_1\ge\dots\ge y_e\ge0$, and $m=p-e$ items of size one with rational values $g_1\ge\dots\ge g_m\ge0$. Write $Q_i$ and $G_l$ for the partial sums of these two lists. A set that attains count $j+1$ will consist of one large item, a number of blocks, and light items. We let $e_j$ be the number of blocks used for the target $X+P_j$, for $0\le j\le k$, and $e'_j$ the number used for $X+H_j$, for $0\le j\le p$. Both sequences start at $0$, increase by $0$ or $1$ at each step, and end at $e_k=e'_p=e$.

\begin{lemma}\label{lem:build}
Suppose that for every triple $(V,j,i)$ equal to $(P,j,e_j)$ with $0\le j\le k$ or to $(H,j,e'_j)$ with $1\le j\le p$ we have
\begin{align}
 V_j-G_{j-i}+G_l&\le V_{i+l} &&(0\le l\le j-i),\label{eq:omit}\\
 V_j-G_{j-i}+G_l-(Q_i-Q_{i'})&\le P_{i'+l} &&(0\le i'<i,\ 0\le l\le m),\label{eq:block}
\end{align}
and that for $0\le j\le k$
\begin{equation}\label{eq:join}
 P_j-G_{j-e_j}+G_l\le H_{e_j+l}\qquad(j-e_j\le l\le m).
\end{equation}
Then every rational $X\ge Q_e+U$ is admissible.
\end{lemma}
\begin{proof}
Put $L=m+1$, $M=2m+2$ and $M'=eM+2m+2$. Take the blocks $(y_i,M)$ and the light items $(g_l,1)$. If $q>p$, also take the \emph{extras} $(\rho_{p+i},M')$ for $1\le i\le q-p$. Let the integer $R$ exceed $L$ plus twice the total size of these items, and let $D=R+L$. For every triple $(V,j,i)$ add a \emph{top item}
\[
 \bigl(X+V_j-Q_i-G_{j-i},\ C-iM-(j-i)\bigr),\qquad C=D\text{ if }V=H,\quad C=R\text{ if }V=P.
\]
If $q>p$, then for $1\le i\le q-p$ also add a top item $\bigl(X+P_p-Q_e-G_m,\ R-eM-m-iM'\bigr)$.

\emph{Values and vertices.} Every top item has size greater than $D/2$, so no two fit together. By \eqref{eq:join} with $j=0$ we have $G_m\le U$, so all values are nonnegative. They are at most $X$, by \eqref{eq:block} with $i'=l=0$ if $i>0$ and by \eqref{eq:omit} with $l=0$ if $i=0$. A top item of the first kind attains its target with the first $i$ blocks and the first $j-i$ light items. One of the second kind attains $X+P_{p+i}$ with all blocks, all light items and the first $i$ extras.

\emph{Sets without a top item.} The blocks and light items together are worth at most $Q_e+G_m\le X$. If a set contains at least one of them and $i$ extras, the extras add at most $P_i$. A set of $i$ extras alone is worth at most $P_i\le X+P_{i-1}$. All these bounds are at most the target at $R$, and hence also at most the one at $D$.

\emph{Top items of the first kind.} Beside such an item there is no room for an extra, or for more than $i$ blocks, even at $D$. With $i'<i$ blocks and $l$ light items the value is at most $X+P_{i'+l}$ by \eqref{eq:block}. With all $i$ blocks, a top item for $H$ does not fit $R$, since $j-i\le m<L$. At its own capacity every such item has room for at most $j-i$ light items, and \eqref{eq:omit} applies. A top item for $P$ used at $D$ may take more light items. Then \eqref{eq:join} gives the bound.

\emph{Top items of the second kind.} Such an item takes at most $i$ extras. Without them its value obeys the bound for the triple $(P,p,e)$, with any number $l\le m=p-e$ of light items. So with $i'$ blocks and $l$ light items it is at most $X+P_{i'+l}$. Here $i'+l\le p$, so the extras add at most what the target at $R$ gains.
\end{proof}

\subsection{A bound for all lengths}
Our first choice of parameters gives all blocks the same value and spreads them evenly.

\begin{theorem}\label{thm:quarter}
Let $e=\lceil k/4\rceil$ if $k\ge2$ and $e=0$ if $k=1$. Every rational $X\ge(e+1)U$ is admissible. In particular $B_{p,q}\le\lceil k/4\rceil+1$.
\end{theorem}

For $k\ge2$ call the positions $k-1$ and $k-4,k-8,\dots$ that are at least $1$ \emph{skipped}. There are $1+\lfloor(k-1)/4\rfloor=e$ of them. For $k=1$ nothing is skipped. Let $e_j$ be the number of skipped positions among $1,\dots,j$, let $e'_j=\min(j,e)$, and let $z_1<\dots<z_{k-e}$ be the positions in $\{1,\dots,k\}$ that are not skipped. Put $y_i=U$ for all $i$ and
\begin{equation}\label{eq:g1}
 g_l=\begin{cases}\max(h_{e+l},\rho_{z_l}),&l\le k-e,\\ h_{e+l},&k-e<l\le m.\end{cases}
\end{equation}
This list is nonincreasing. The next lemma explains the spacing.

\begin{lemma}\label{lem:window}
Let a window of $y\ge1$ consecutive positions in $\{1,\dots,k\}$ contain $f$ skipped positions, and let $f'$ skipped positions lie to its right. Then $c(y+f'-c)\le(f+f')y$ for all integers $1\le c\le y$.
\end{lemma}
\begin{proof}
For $k=1$ both sides are $0$. Let $k\ge2$. If $f'\ge y$, the left side is nondecreasing in $c\le y$ and equals $f'y$ at $c=y$. Let $f'<y$. The left side is at most $\lfloor(y+f')^2/4\rfloor$, so it suffices that $4(f+f')y\ge(y+f')^2-1$.

If $f'=0$, the window ends at $k$ or $k-1$. For $y=1$ the only case is $c=1$, and the left side of the claim is $0$. For $y\ge2$ the window contains $k-1$ and every $k-4i\ge1$ with $1\le i\le(y-1)/4$, so $f\ge\lceil y/4\rceil$.

If $f'=1$, the window ends at $k-i$ with $i\in\{2,3,4\}$ and contains every multiple of $4$ in $[i,i+y-1]$ as a distance from $k$. So $f\ge\lfloor(y+1)/4\rfloor\ge(y-2)/4$ and $4(f+1)y\ge y^2+2y$.

If $f'\ge2$, the window lies to the left of $k-4$, where every fourth position is skipped, so $f\ge(y-3)/4$. As $y\ge f'+1$,
\[
 4(f+f')y-(y+f')^2\ge y(2f'-3)-f'^2\ge f'^2-f'-3\ge-1. \qedhere
\]
\end{proof}

\begin{lemma}\label{lem:pool}
The numbers $g_l$ in \eqref{eq:g1} satisfy \eqref{eq:join}.
\end{lemma}
\begin{proof}
Fix $x$ in place of $j$ and put $a_x=x-e_x$. We must show that
\begin{equation}\label{eq:poolgoal}
 P_x+\sum_{i=1}^{l}g_{a_x+i}\le H_{x+l}\qquad(0\le l\le m-a_x).
\end{equation}
Beyond $l=k-e-a_x$ each new term $h_{e+a_x+l}$ is at most $h_{x+l}$. So let $l\le k-e-a_x$. For $l=0$ this is dominance. Let $l\ge1$, let $\omega=e-e_x$ be the number of skipped positions after $x$, and put $Y=k-x$. Since $e+a_x=x+\omega$, the terms are $g_{a_x+i}=\max(h_{x+\omega+i},\rho_{z_{a_x+i}})$.

\emph{Reduction to counts.} Let $\mathcal B$ be the set of $i\le l$ for which the second entry is the larger one, and let $\beta(i)$ be the number of elements of $\mathcal B$ up to $i$. For $0\le y\le Y$ let $n(y)$ be the smaller of $l$ and the number of unskipped positions among $x+1,\dots,x+y$. Then $\Omega(y)=\beta(n(y))$ counts the positions among them that $\mathcal B$ uses. Let $\hat\Omega$ be the least concave majorant of $\Omega$ on $\{0,\dots,Y\}$. Its increments $M_1\ge\dots\ge M_Y$ lie in $[0,1]$. Since $\rho$ is nonincreasing, summation by parts gives
\[
 P_x+\sum_{i\in\mathcal B}\rho_{z_{a_x+i}}\le P_x+\sum_{y=1}^{Y}M_y\rho_{x+y}.
\]
The right side is a convex combination of $P_x,\dots,P_{x+Y}$. By dominance it is at most the same combination of $H_x,\dots,H_{x+Y}$, which is $H_x+\sum_yM_yh_{x+y}$. As $h$ is nonincreasing and nonnegative, a second summation by parts shows that \eqref{eq:poolgoal} follows from
\begin{equation}\label{eq:counts}
 \hat\Omega(c)+\#\{i\le l:\ i\notin\mathcal B,\ \omega+i\le c\}\le\min(c,l)\qquad(1\le c\le Y).
\end{equation}

\emph{The counts.} We have $\hat\Omega(c)\le\min(c,\beta(l))$. This proves \eqref{eq:counts} for $c\le\omega$, and for $c\ge\omega+l$ too, where the second term is $l-\beta(l)$. Note that $\omega+l\le Y$, because $l\le k-e-a_x$. Let $\omega<c<\omega+l$ and $i_0=c-\omega$. The second term is $i_0-\beta(i_0)$, so the claim is
\[
 \hat\Omega(c)\le\beta(i_0)+\min(l-i_0,\,\omega).
\]
The bound with $l-i_0$ follows from $\hat\Omega(c)\le\beta(l)$. For the bound with $\omega$, write $\hat\Omega(c)$ as the value at $c$ of a chord of $\Omega$ between some $c_1\le c\le c_2$, and put $n_1=n(c_1)$ and $n_2=n(c_2)$. At most $\omega$ of the positions $x+1,\dots,x+c$ are skipped, so $n_2\ge n(c)\ge i_0$.

Suppose $n_1\ge i_0$. Then $\Omega(c_1)-\beta(i_0)\le n_1-i_0\le c_1-i_0$, and the same holds for $c_2$. The chord at $c$ gives $\hat\Omega(c)-\beta(i_0)\le c-i_0=\omega$.

Suppose $n_1<i_0$. Then $c_1<c_2$, $\Omega(c_1)\le\beta(i_0)$ and $\Omega(c_2)\le\beta(i_0)+n_2-i_0$, so
\[
 \hat\Omega(c)-\beta(i_0)\le\frac{c-c_1}{c_2-c_1}(n_2-i_0)\le\frac c{c_2}(n_2-c+\omega).
\]
Let $f$ of the positions $x+1,\dots,x+c_2$ be skipped and put $f'=\omega-f$. Then $n_2\le c_2-f$, and the right side is at most $c(c_2+f'-c)/c_2$. By Lemma~\ref{lem:window} this is at most $f+f'=\omega$.
\end{proof}

\begin{proof}[Proof of Theorem~\ref{thm:quarter}]
We check the other two conditions of Lemma~\ref{lem:build}. In \eqref{eq:omit} the omitted terms $g_{l+1},\dots,g_{j-i}$ are at least $j-i-l$ different entries of $V$ with indices up to $j$. For $V=P$ these are the $\rho_{z_l}$. For $V=H$ use $g_l\ge h_{e+l}$ if $i=e$, and note that $j-i=0$ if $i<e$. This proves \eqref{eq:omit}. With $l=0$ it gives $V_j-G_{j-i}\le V_i\le H_e$. Each $g_l$ is either $h_{e+l}$ or at most $\rho_l$, so $G_l\le H_{e+l}-H_e+P_l$. For $i'<i$ the left side of \eqref{eq:block} is therefore at most $H_{e+l}+P_l-U\le P_l$. Now apply Lemma~\ref{lem:build} with $Q_e=eU$.
\end{proof}

\subsection{Matching surpluses to deficits}
For long lists the blocks can be cheaper than $U$ and better placed.

\begin{theorem}\label{thm:transport}
For every integer $1\le\tau\le k$, each rational $X$ with
\[
 \frac XU\ge\max\Bigl\{\frac{4k}{27},\,\frac{k(p-k)}{4p}\Bigr\}+4\tau+\Bigl\lceil\frac{k-\tau}\tau\Bigr\rceil+2
\]
is admissible. In particular $B_{p,q}\le\max\{\frac{4k}{27},\frac{k(p-k)}{4p}\}+4\sqrt k+6$.
\end{theorem}

The last claim follows with $\tau=\lceil\sqrt k/2\rceil$. For the rest of the section put
\[
 \sigma_i=\pos{h_i-\rho_i},\qquad \delta_i=\pos{\rho_i-h_i},\qquad
 \Psi_i=H_i-P_i+\sum_{l=i+1}^{p}\sigma_l=\sum_{l=1}^p\sigma_l-\sum_{l=1}^i\delta_l
 \quad(0\le i\le p).
\]
We call $\sigma_i$ a \emph{surplus} and $\delta_i$ a \emph{deficit}. The numbers $\Psi_i$ are nonincreasing and lie in $[0,U]$.

For each $j\le k$ with $\delta_j>0$, in increasing order of $j$, supply $\delta_j$ from the earliest unused surplus, exhausting each source before moving to the next. By dominance the indices $i<j$ suffice. Let $t_{ij}$ be the amount taken from $i$ for $j$, and put
\[
 \lambda_i=\sum_{j:\,t_{ij}>0}\frac{t_{ij}}{h_i-h_j}\qquad(1\le i\le k).
\]
We will skip about $\lambda_i$ of position $i$, at a price of about $\Psi_i$ per skipped position. If $t_{ij}>0$, then $h_i-h_j\ge\sigma_i+\delta_j$, because $\rho_i\ge\rho_j$. Hence $\lambda_i\le1$, the corresponding sum over $i$ is at most $1$ for each $j$, and
\begin{equation}\label{eq:harmonic}
 \frac{t_{ij}}{h_i-h_j}\le\frac{t_{ij}}4\Bigl(\frac1{\sigma_i}+\frac1{\delta_j}\Bigr).
\end{equation}

\begin{lemma}\label{lem:price}
$\displaystyle\sum_{i=1}^k\lambda_i\Psi_i\le U\max\Bigl\{\frac{4k}{27},\,\frac{k(p-k)}{4p}\Bigr\}$.
\end{lemma}
\begin{proof}
If there is no deficit up to $k$, the left side is zero. Otherwise let $\ell\le k$ be the last index with a deficit. Then $\lambda_i=0$ for $i>\ell$. No index is both a source and a destination, so summing \eqref{eq:harmonic} gives $\sum\lambda_i\le\ell/4$. Surpluses past $\ell$ add to at most $U-H_\ell$. They contribute at most $\frac\ell4(U-H_\ell)$ to the sum. Let $C_0$ be the rest, in which $\Psi_i$ is replaced by $\Psi_i-\sum_{l>\ell}\sigma_l$. We show that
\begin{equation}\label{eq:prefix}
 C_0\le\tfrac{4\ell}{27}(H_\ell-\ell h_\ell).
\end{equation}

\emph{Records.} Let $b_i=h_i-h_\ell$ and $r_i=\rho_i-h_\ell$ for $i\le\ell$. These are nonnegative, since $\rho_\ell>h_\ell$, and all differences are unchanged. Make a \emph{transfer record} $z=(i,j,t)$ for each $t=t_{ij}>0$, and an \emph{unused record} $(i,\infty,t)$ for each part $t>0$ of a surplus $\sigma_i$ with $i\le\ell$ that is not used. The matching uses the sources in order, so $i_w\ge i_z$ for every unused record $w$ and every transfer record $z$. Equality is possible only at the last source, which may be used in part. For a transfer record put
\[
 n_z=t\Bigl(\frac1{\sigma_i}+\frac1{\delta_j}\Bigr),\qquad
 u_z=t\Bigl(\frac{b_i}{\sigma_i}+\frac{b_j}{\delta_j}\Bigr),\qquad
 l_z=\frac t{b_i-b_j},
\]
and for an unused one $n_z=t/\sigma_i$, $u_z=tb_i/\sigma_i$ and $l_z=0$. Each index is charged at most once in total, so $\sum n_z\le\ell$ and $\sum u_z\le H_\ell-\ell h_\ell$. We write $i_z,j_z,t_z$ for the entries of $z$. Then
\[
 C_0=\sum_{z,w}l_zt_w\mathbf 1[i_z<j_w],
\]
because the surpluses up to $\ell$ add to $\sum_wt_w$ and the deficits up to $i_z$ are those of the records with $j_w\le i_z$. So \eqref{eq:prefix} follows by summing the pair inequality
\begin{equation}\label{eq:pairs}
 l_zt_w\mathbf 1[i_z<j_w]+l_wt_z\mathbf 1[i_w<j_z]\le\tfrac4{27}(n_zu_w+n_wu_z)
\end{equation}
over all ordered pairs, including $z=w$, and halving.

\emph{Separated records.} Suppose $j_z\le i_w$. Then the second indicator is zero. We have $l_z\le n_z/4$ by \eqref{eq:harmonic} and $t_w\le u_w$, since $b_{i_w}\ge\sigma_{i_w}$. The ratios $u_z/n_z$ and $u_w/n_w$ are weighted averages of $b$ over the indices of the two records, so $n_wu_z\ge n_zu_w$. Hence the left side is at most $\frac18(n_zu_w+n_wu_z)$. The case $j_w\le i_z$ is the same, and two unused records contribute nothing.

\emph{Overlapping transfers.} Otherwise put $r=r_{\max(i_z,i_w)}$, which is positive since $\rho_\ell>h_\ell$. For a transfer record $z$ of the pair put
\[
 x_z=\frac{b_{i_z}-r}r,\qquad y_z=\frac{r-b_{j_z}}r,\qquad N_z=\frac1{x_z}+\frac1{y_z},\qquad v_z=\frac{x_z}{x_z+y_z}.
\]
We have $r_{i_z}\ge r\ge r_{j_z}$, so $\sigma_{i_z}\le rx_z$ and $\delta_{j_z}\le ry_z$, with $x_z>0$ and $0<y_z\le1$. Since $\frac{1+x_z}{x_z}+\frac{1-y_z}{y_z}=N_z$, this gives
\[
 n_z\ge\frac{t_z}rN_z,\qquad u_z\ge t_zN_z,\qquad l_z=\frac{t_z}{r(x_z+y_z)} .
\]
Moreover $1/N_z=y_zv_z\le v_z$ and $1/((x_z+y_z)N_z)=v_z(1-v_z)$. If both records are transfers, the left side of \eqref{eq:pairs} divided by $n_zu_w+n_wu_z$ is at most
\[
 \tfrac12v_zv_w(2-v_z-v_w)\le\tfrac4{27},
\]
by the inequality of arithmetic and geometric means for the three factors.

\emph{One unused record.} Let $w$ be unused. Then $i_w\ge i_z$ and $r=r_{i_w}$. Put $x_w=\sigma_{i_w}/r\le x_z$, so that $n_w=t_w/(rx_w)$ and $u_w=t_w(1+1/x_w)$. As $x_z\le v_z/(1-v_z)$, the ratio is at most
\[
 \frac{v_z(1-v_z)}{1+2/x_w}\le\frac{v_z^2(1-v_z)}{2-v_z}\le v_z^2(1-v_z)\le\frac4{27}.
\]
This proves \eqref{eq:pairs} and \eqref{eq:prefix}.

\emph{Conclusion.} We have $U-H_\ell\le(p-\ell)h_\ell$, hence $U-H_\ell\le\frac{p-\ell}p(\ell h_\ell+U-H_\ell)$. The two parts of the sum are therefore at most $\frac{4\ell}{27}(H_\ell-\ell h_\ell)$ and $\frac{\ell(p-\ell)}{4p}(\ell h_\ell+U-H_\ell)$. The two amounts in parentheses add to $U$, so the sum is at most $\max\{\frac{4\ell}{27},\frac{\ell(p-\ell)}{4p}\}U$. This maximum is nondecreasing in $\ell$, because the second term is the larger one only for $\ell\le\frac{11}{27}p$, where it increases.
\end{proof}

\subsection{Choosing the positions}
Divide the first $k-\tau$ positions into $\lceil(k-\tau)/\tau\rceil$ intervals of length $\tau$, the last one possibly shorter. In an interval that ends at $b$ call a position $i$ \emph{active} if $\rho_i<h_b$. The active positions form a suffix of the interval, and all of them have a surplus. Skip the last $\lceil\sum\lambda_i\rceil$ positions of the interval, with the sum over its active positions. This number is at most the number of active positions. Also skip the last $\tau$ positions up to $k$. Let $c_1<\dots<c_e$ be the skipped positions and $z_1<\dots<z_{k-e}$ the others. Since $\Psi$ is nonincreasing with values in $[0,U]$ and $\lambda_i\le1$,
\begin{equation}\label{eq:round}
 \sum_{i=1}^{e-\tau}\Psi_{c_i}\le\sum_{i=1}^k\lambda_i\Psi_i+\Bigl\lceil\frac{k-\tau}\tau\Bigr\rceil U .
\end{equation}
Indeed, among all ways to spread a given total weight over an interval with at most $1$ at each position, filling the last positions first costs least, and rounding the total up costs at most $U$.

Let $e_j$ be the number of skipped positions among $1,\dots,j$. In $h$ we retain the positions $z_1+\tau,\dots,z_{k-e}+\tau$, which are at most $k$, and all positions after $k$. Let $e'_j$ be the number of the other positions among $1,\dots,j$. Then $e'_j=e$ for $j\ge k$, and
\begin{equation}\label{eq:shiftcount}
 e_j\le e'_j\le e_j+\tau\qquad(0\le j\le k).
\end{equation}
The light items have the values
\begin{equation}\label{eq:g2}
 g_l=\begin{cases}\max(h_{z_l+\tau},\rho_{z_l}),&l\le k-e,\\ h_{e+l},&k-e<l\le m.\end{cases}
\end{equation}
This list is nonincreasing. Every $g_l$ is at least the $l$th retained entry of $h$, and for $l\le k-e$ also at least the $l$th retained entry of $\rho$. So \eqref{eq:omit} holds, because the omitted terms $g_{l+1},\dots,g_{j-i}$ are worth at least $j-i-l$ different entries of $V$ with indices up to $j$.

\begin{lemma}\label{lem:pool2}
The numbers $g_l$ in \eqref{eq:g2} satisfy \eqref{eq:join}.
\end{lemma}
\begin{proof}
For $0\le x\le y\le k$ put $I=(x,y]$ and $\varphi=e_y-e_x$. We claim that
\begin{equation}\label{eq:intervals}
 P_x+\sum_{l:\,z_l\in I}g_l\le H_{y-\varphi}.
\end{equation}
We use induction on $y$. For $y=x$ this is dominance. If $y$ is skipped, neither side changes. If $y$ is retained and $h_y\ge\rho_y$, the left side grows by at most $h_y\le h_{y-\varphi}$. So let $y$ be retained with a deficit.

\emph{The active positions in $I$.} In an interval of the division that ends at $b$, every retained position $z_l$ has $h_{z_l+\tau}\le h_b$. So $g_l=\rho_{z_l}$ if $z_l$ is not active, and $g_l\le h_b$ if it is. The interval that contains $y$ has no active position up to $y$, since $\rho_y>h_y\ge h_b$. Hence the active positions of $I$ in each interval form a suffix $\mathcal S$ of that interval. The skipped positions of the interval are its last ones. If $f$ of them lie in $\mathcal S$, then $f\ge\sum_{\mathcal S}\lambda_i$, because either all skipped positions of the interval lie in $\mathcal S$, or all of $\mathcal S$ is skipped. Choose $\theta_i\in[\lambda_i,1]$ for $i\in\mathcal S$ with sum $f$. All $h_i$ with $i\in\mathcal S$ are at least $h_b$, so the retained positions of $\mathcal S$ contribute at most $\sum_{\mathcal S}(1-\theta_i)h_i$ to the left side of \eqref{eq:intervals}.

\emph{Moving weight.} Let $\mathcal I$ be the union of these suffixes. Then $H_y$ less the left side of \eqref{eq:intervals} is at least
\[
 H_x-P_x+\sum_{i\in I\setminus\mathcal I}\sigma_i-\sum_{j\in I}\delta_j+\sum_{i\in\mathcal I}\theta_ih_i .
\]
Transfers into $I$ from indices up to $x$ amount to at most $H_x-P_x$, and those from $I\setminus\mathcal I$ to at most the first sum. For each remaining transfer, from $i\in\mathcal I$ to $j\in I$, move a weight $t_{ij}/(h_i-h_j)$ from $\theta_i$ to position $j$. This lowers the weighted sum of $h$ by exactly $t_{ij}$. All weights stay in $[0,1]$, by the bounds on $\lambda_i$ and on the corresponding sums at $j$. Their total is $\varphi$, since no skipped position lies in $I\setminus\mathcal I$: the skipped positions of each interval are active, and the interval of $y$ has no active position up to $y$. So the last display is at least the sum of the last $\varphi$ entries of $h$ up to $y$. This proves \eqref{eq:intervals}.

Letting $y$ vary gives \eqref{eq:join} for $l\le k-e$. Beyond that each new term $h_{e+l}$ is at most $h_{e_j+l}$.
\end{proof}

\subsection{The values of the blocks}
Give the blocks the values
\[
 y_i=\begin{cases}
 2U,&1\le i\le\tau,\\
 \min\{2U,\ \Psi_{c_{i-\tau}}+\tau(h_{i-\tau}+\rho_{i-\tau})+\rho_i\},&\tau<i\le e.
 \end{cases}
\]
They are nonincreasing, and $y_i\ge\rho_i$. By \eqref{eq:round} and Lemma~\ref{lem:price},
\begin{equation}\label{eq:budget}
 Q_e+U\le U\max\Bigl\{\frac{4k}{27},\,\frac{k(p-k)}{4p}\Bigr\}+\Bigl(4\tau+\Bigl\lceil\frac{k-\tau}\tau\Bigr\rceil+2\Bigr)U ,
\end{equation}
since the terms $\tau(h_{i-\tau}+\rho_{i-\tau})$ add to at most $2\tau U$ and the terms $\rho_i$ to at most $U$.

\begin{lemma}\label{lem:blocks2}
These choices satisfy \eqref{eq:block}.
\end{lemma}
\begin{proof}
Let $(V,j,i)$ be a triple and let $i'<i$. The values $y_b$ with $i'<b<i$ are at least $\rho_b$. If $y_i=2U$, then \eqref{eq:block} holds because $V_j\le U$ and $G_l\le U$. The second bound is \eqref{eq:join} with $j=0$. Otherwise $i>\tau$ and $y_i=\Psi_{c_{i-\tau}}+\tau(h_{i-\tau}+\rho_{i-\tau})+\rho_i$. Here $j\ge i>\tau$, and $c_{i-\tau}\le j$ by \eqref{eq:shiftcount} if $j\le k$ and trivially if $j>k$. We show that
\begin{equation}\label{eq:excess}
 V_j-G_{j-i}+G_l-P_{i+l}\le\Psi_j+\tau(h_{i-\tau}+\rho_{i-\tau})\le y_i-\rho_i .
\end{equation}
This suffices, because $P_{i+l}-P_{i'+l}\le\sum_{b=i'+1}^i\rho_b$. The second inequality holds since $\Psi$ is nonincreasing.

\emph{Few light items.} Let $l\le j-i$. If $V=P$, the left side of \eqref{eq:excess} is at most $0$ by \eqref{eq:omit}. If $V=H$ and $l<b\le j-i$, then $g_b\ge\rho_{i+b}$. For $b\le k-e$ this holds because $z_b$ is at most the $b$th retained position of $h$, which is at most $i+b$. For $b>k-e$ we have $j>k$, so $i=e$ and $i+b>k$. If $q\le p$, then $\rho_{i+b}=0$. If $q>p$, then $k=p$ and there is no such $b$. So the left side is at most $H_j-P_j\le\Psi_j$.

\emph{Many light items.} Let $l>j-i$. For $b>k-e$ put $z_b=e+b$. Then
\begin{equation}\label{eq:late}
 z_b\ge j-\tau+(b-j+i)\qquad(j-i<b\le m).
\end{equation}
For $j\le k$ this holds because at most $j-i$ of the $z_b$ are at most $j-\tau$. Indeed, if $V=H$ these $z_b$ correspond to the $j-i$ retained positions of $h$ up to $j$, and if $V=P$ only $j-i$ of the $z_b$ are at most $j$. For $j>k$ it holds because $i=e$ and $z_b=i+b$. By \eqref{eq:g2}, $g_b\le\rho_{z_b}+\sigma_{z_b}$ for each such $b$. Therefore
\[
 G_l-G_{j-i}\le P_{i+l-\tau}-P_{j-\tau}+\sum_{b=j-\tau+1}^p\sigma_b
 \le P_{i+l}-P_j+\sum_{b=j+1}^p\sigma_b+\tau(h_{i-\tau}+\rho_{i-\tau}),
\]
because each of the $\tau$ entries $\rho_b$ and $\sigma_b$ with $j-\tau<b\le j$ is at most $\rho_{i-\tau}$ and $h_{i-\tau}$, respectively. As $V_j\le H_j$, the left side of \eqref{eq:excess} is at most $H_j-P_j+\sum_{b>j}\sigma_b+\tau(h_{i-\tau}+\rho_{i-\tau})$. This is the bound in \eqref{eq:excess}.
\end{proof}

\begin{proof}[Proof of Theorem~\ref{thm:transport}]
All conditions of Lemma~\ref{lem:build} hold, and \eqref{eq:budget} bounds $Q_e+U$.
\end{proof}

\begin{proof}[Proof of Theorem~\ref{thm:main}]
Combine Theorems~\ref{thm:lower}, \ref{thm:quarter} and~\ref{thm:transport}.
\end{proof}

\section{Open questions}\label{sec:open}

\begin{enumerate}[label=\arabic*.]
\item \emph{Equal lengths.} Does $A_{p,p}/p$ converge, and to what? Corollary~\ref{cor:main} places its limit points in $[\frac1{16},\frac4{27}]$. The constant $\frac4{27}$ is exact for the cost in Lemma~\ref{lem:price}. For $h=(3)^n$ with a small tail of $2n$ entries and $\rho=(1)^{3n}$ the sum there is close to $\frac4{27}kU$. Sharpening the estimate of this same cost alone cannot lower the coefficient.
\item \emph{Two thresholds.} For a single pair the two infima can differ (Proposition~\ref{prop:gap}). Can $A_{p,q}$ and $B_{p,q}$ differ? Both bounds of Theorem~\ref{thm:main} treat them alike.
\item \emph{Lower-order terms.} The lower bound of Theorem~\ref{thm:main} has a bounded error, and the upper bound an error $4\sqrt k+6$. Is the error $O(\sqrt q)$ in Corollary~\ref{cor:main} of the right order?
\item \emph{Short lists.} For which $p$ and $q$ is every $X\ge U$ admissible? Theorem~\ref{thm:exact} shows that $X=U$ can fail at $q=3$ and $p=8$.
\end{enumerate}

\section*{Data availability}
No data were used, and no computation is part of a proof. The accompanying package \citep{chaudhary2026code} contains exact programs that build the instances of Theorems~\ref{thm:exact}, \ref{thm:quarter} and~\ref{thm:transport} and of Proposition~\ref{prop:gap} and check both hulls. They use only the Python standard library. \ifreleased The code is archived at \url{https://doi.org/10.5281/zenodo.25472018} (version 1.0.0; all versions: \url{https://doi.org/10.5281/zenodo.25472017}) and developed at \url{https://github.com/methodtrace/2026-common-increment-knapsack-hulls}.\else When the paper is released, the code will be archived at \url{https://doi.org/10.5281/zenodo.25472018} and available at \url{https://github.com/methodtrace/2026-common-increment-knapsack-hulls}.\fi

\printcredits

\section*{Declaration of competing interest}
The authors declare that they have no known competing financial interests or personal relationships that could have appeared to influence the work reported in this paper.

\section*{Funding}
This research did not receive any specific grant from funding agencies in the public, commercial, or not-for-profit sectors.

\section*{Declaration of generative AI and AI-assisted technologies in the manuscript preparation process}
During the preparation of this work the authors used Claude Opus (Anthropic) in order to search the literature and assist in writing and checking proofs and text, under the authors' direction. After using this tool, the authors reviewed and edited the content as needed and take full responsibility for the content of the published article.

\renewcommand{\bibfont}{\fontsize{8pt}{9.4pt}\selectfont}
\bibliographystyle{cas-model2-names}
\bibliography{refs}
\end{document}